\documentclass[11pt,reqno]{amsart}
\usepackage[a4paper,margin=28mm,top=27mm,bottom=27mm]{geometry}
\usepackage{amsmath,amssymb,mathtools,microtype,needspace}
\usepackage[unicode,hidelinks]{hyperref}
\hypersetup{pdfauthor={Shujun Shi and Yuzhou Zhang},pdftitle={A sharp Liouville theorem and critical rigidity for p-Monge–Ampère equations of Lane–Emden type}}
\newtheorem{theorem}{Theorem}[section]
\newtheorem{proposition}[theorem]{Proposition}
\newtheorem{lemma}[theorem]{Lemma}
\numberwithin{equation}{section}
\newcommand{\R}{\mathbb R}
\newcommand{\Pc}{\mathcal P_p}
\newcommand{\LL}{\mathcal L}
\newcommand{\Gg}{\mathcal G}
\newcommand{\tr}{\operatorname{tr}}
\newcommand{\av}{\mathop{\mathrm{avg}}}
\newcommand{\gs}{\gamma_{*}}
\newcommand{\glow}{\gamma_{0}}
\newcommand{\eps}{\varepsilon}
\newcommand{\dd}{\,\mathrm d}
\title[Liouville theorem for $p$-Monge--Ampère equations]
{A sharp Liouville theorem and critical rigidity for
$p$-Monge--Ampère equations of Lane--Emden type}
\author{Shujun Shi}
\author{Yuzhou Zhang}
\address{School of Mathematical Sciences, Harbin Normal University, Harbin 150025, Heilongjiang Province, China}
\email[Shujun Shi]{shjshi@hrbnu.edu.cn}
\email[Yuzhou Zhang]{yuzhouzhang@stu.hrbnu.edu.cn}

\date{}
\begin{document}
\begin{abstract}
For $3\le p<n$ and $\gamma\in\mathbb R$, we prove that the $p$-Monge–Ampère equation $F_p(-D^2u)=u^\gamma$ in $\mathbb R^n$ admits a positive admissible $C^2$ solution if and only if $\gamma\ge\gamma_*:=\frac{p(n+2)}{n(p-2)}$. Here $pF_p(A)$ is the geometric mean of all $p$-fold sums of the eigenvalues of $A$. At the critical exponent, all such solutions are translates and dilates of an explicit radial solution. No symmetry, boundedness or decay assumption is imposed. A sharp inequality for the linearized operator yields a gradient estimate that reduces the classification to proving that every critical solution attains a finite maximum. We establish this by a second rescaling and a one-sided estimate for the radial derivative.
\end{abstract}
\maketitle

\section{Introduction}
We consider the equation of Lane--Emden type
\begin{equation}\label{eq:main}
 F_p(-D^2u)=u^\gamma,\qquad u>0\quad\text{in }\R^n,
\end{equation}
where $\gamma\in\R$. For an integer $1\le p\le n$, let $N=\binom np$.
If $A$ is a real symmetric matrix with eigenvalues $\lambda_1,\ldots,\lambda_n$,
write $s_I(A)=\sum_{i\in I}\lambda_i$ for $I\subset\{1,\ldots,n\}$.
The admissible cone and the normalized $p$-Monge--Ampère operator are
\begin{equation}\label{eq:def}
 \Pc=\{A:s_I(A)>0\text{ for all } |I|=p\},\qquad
 F_p(A)=\frac1p\left(\prod_{|I|=p}s_I(A)\right)^{1/N}.
\end{equation}
A solution $u\in C^2(\R^n)$ is admissible if $-D^2u\in\Pc$ everywhere.
The operator in \eqref{eq:def} is homogeneous of degree one and $F_p(I_n)=1$.
If we write $\mathcal M_p[v]=\prod_{|I|=p}s_I(D^2v)$,
equation \eqref{eq:main} reads $\mathcal M_p[-u]=p^N u^{N\gamma}$.

For $p=n$, equation \eqref{eq:main} reduces to the classical Lane--Emden
equation $-\Delta u=nu^\gamma$. In dimension $n\ge3$, Gidas and Spruck
\cite{GS} proved nonexistence for $1<\gamma<(n+2)/(n-2)$, and Caffarelli,
Gidas and Spruck \cite[Corollary~8.2(b)]{CGS} classified the positive entire
solutions at $\gamma=(n+2)/(n-2)$.

When $p=1$ or $p=2$, admissibility alone rules out positive entire solutions.
Indeed, the least $p$-fold eigenvalue sum of $-D^2u$ is the minimum
of its trace over all $p$-dimensional subspaces \cite{HL}. Thus $u$ is
strictly superharmonic on every affine $p$-plane. For $p=1$ we have
$F_1(A)=(\det A)^{1/n}$ on the positive definite cone. The restriction of $u$ to each line
would be strictly concave, whereas every positive concave function on
$\R$ is constant. For $p=2$, the circular mean $m$ on any affine two-plane
satisfies $m'(0)=0$ and $(rm')'<0$ for $r>0$. Hence $rm'(r)\le m'(1)<0$ for $r\ge1$, contradicting
positivity upon integration.

We shall consider the case $3\le p<n$. The radial equation
has a critical exponent $\gs$ and admits an explicit family of solutions
at $\gs$. Our purpose is to determine whether the same exponent is
sharp for all positive admissible solutions and whether all critical
solutions belong to this family. Our main result is the following.

\Needspace{15\baselineskip}
\begin{theorem}\label{thm:main}
Let $p$ and $n$ be integers with $3\le p<n$, and set
\[
 h=p-2,\qquad \gs=\frac{p(n+2)}{n(p-2)}.
\]
\begin{itemize}
\item[\rm(i)] If $\gamma<\gs$, then \eqref{eq:main} has no positive
admissible solution in $C^2(\R^n)$.
\item[\rm(ii)] If $\gamma=\gs$, then all positive admissible solutions
of \eqref{eq:main} in $C^2(\R^n)$ are given by
\begin{equation}\label{eq:bubble}
 U_{M,z}(x)=M\left(1+\frac{M^{\gs-1}}{h}|x-z|^2\right)^{-h/2},
 \qquad M>0,\quad z\in\R^n.
\end{equation}
\end{itemize}
\end{theorem}

We impose no symmetry, boundedness or decay condition on $u$.
In part~\textup{(ii)} the maximum $M$ is attained at a unique point $z$.
For $\gamma>\gs$, there is a unique positive radial solution with
prescribed center and central value (Proposition~\ref{prop:supercritical}).
Thus $\gs$ is the exact threshold for existence.

It is useful to distinguish the exponent $\gs$ from the lower exponent
$\glow=p/(p-2)$. There is a positive admissible entire solution of the inequality
$F_p(-D^2u)\ge u^\gamma$ precisely for $\gamma>\glow$
(Proposition~\ref{prop:low}). The difference between the two exponents is
\[
 \gs-\glow=\frac{2p}{n(p-2)}.
\]
Thus the main issue in part~\textup{(i)} is to exclude solutions of the
equation in the interval $\glow<\gamma<\gs$. The example in
\eqref{eq:supersol} shows that an argument using only the supersolution
inequality cannot suffice in this interval.

There is a related result for the truncated Laplacian
$\mathcal P_p^+(B)$, the sum of the largest $p$ eigenvalues of $B$.
For $\gamma>0$, Birindelli, Galise and Leoni
\cite[Theorem~1.3]{BGL} obtained the same lower exponent for positive
supersolutions of $\mathcal P_p^+(D^2u)+u^\gamma=0$. In our notation
\[
 -\mathcal P_p^+(D^2u)/p
 =\min_{|I|=p}s_I(-D^2u)/p\le F_p(-D^2u).
\]
In particular, a lower bound for $F_p$ does not give the corresponding
lower bound for the minimum. The rescaled limit in Section~\ref{sec:neck}
will satisfy $\mathcal P_p^+(D^2V)=0$.

Dinew \cite{Dinew} proved that entire $p$-plurisubharmonic solutions of
$\mathcal M_p[v]=1$ with two-sided quadratic
growth are quadratic polynomials. Chu and Dinew
\cite[Corollary~1.4]{CD} obtained the same conclusion under a quadratic
lower growth bound and a uniform lower bound for all $(p-1)$-fold sums
of the eigenvalues of $D^2v$. In dimension three, Dong \cite{Dong}
proved a Liouville theorem for $p=2$ under a cone condition and
a quadratic lower growth bound. For the Dirichlet problem on Riemannian manifolds we refer
to Dong, Niu and Nizhamuding \cite{DNN}. When $p=n-1$,
$\mathcal M_{n-1}[v]=\det((\Delta v)I_n-D^2v)$. Related results on the
Dirichlet problem, boundary blow-up and entire solvability can be found
in Jiao and Liu \cite{JL}, Ji, Deng and Jiang \cite{JDJ}, and Jiang,
Ji and Li \cite{JJL}, respectively.

The radial equation derived in Section~\ref{sec:radialode} belongs to the
class of weighted equations studied by Clément, de Figueiredo and
Mitidieri \cite{CDM}. Their formula for the extremals gives the profile
\eqref{eq:bubble} for every $3\le p<n$, including the case in which
$n/p$ is not an integer. To explain the relation with the $k$-Hessian
equation, suppose $n=pk$ for some integer $k\ge2$. If $u$ is an admissible radial solution of \eqref{eq:main},
$n-1$ eigenvalues of $-D^2u$ coincide and Lemma~\ref{lem:comparison}
gives
\[
 \binom nk^{-1}\sigma_k(-D^2u)=F_p(-D^2u)^k=u^{k\gamma}.
\]
The critical power $s_k=k(n+2)/(n-2k)$ for the $k$-Hessian equation is
one less than the Hessian--Sobolev exponent $n(k+1)/(n-2k)$
\cite{CW,Tso,XJW}. In particular, $k\gs=s_k$. See Chou, Geng and
Yan \cite{CGY} for the critical Dirichlet problem with a lower-order
term and Wang and Lei \cite{WL} for the radial problem in $\R^n$.

For $2\le k<n/2$, Dai, Fu, Gui and Qin \cite{DFGQ} proved that the
only nonnegative $C^2$ entire solution of $\sigma_k(-D^2u)=u^s$
with $-D^2u\in\overline{\Gamma}_k$ is zero when $nk/(n-2k)<s<s_k$.
They also classified the nonzero solutions in this class at $s=s_k$.
Returning to $n=pk$, we see that for a general solution of
\eqref{eq:main}, Lemma~\ref{lem:comparison} gives only
\begin{equation}\label{eq:hessiancomparison}
 \binom nk^{-1}\sigma_k(-D^2u)\ge u^{k\gamma}.
\end{equation}
The distinction is already apparent for $A=\operatorname{diag}(2,2,1,\ldots,1)$.
In a partition into $k$ sets of size $p$, the product of the normalized
sums is $1+2/p$ if the two entries equal to $2$ occur in the same set,
and $(1+1/p)^2$ otherwise. Thus the arithmetic-geometric mean inequality
in Lemma~\ref{lem:comparison} is strict for this matrix. Hence
\eqref{eq:hessiancomparison} alone does not allow us to apply the
classification in \cite{DFGQ}. We shall use all the $p$-fold sums in
the linearization of $F_p$.

We briefly describe the proof. The value and the gradient
of the solution \eqref{eq:bubble} at any one point determine its
maximum $M$. Applying the same relation to $u$ and $|Du|$, we obtain
an auxiliary function $P$. At a stationary point of $P$ with $Du\ne0$,
$Du$ is an eigenvector of $D^2u$. We separate the contribution of this
eigenvalue in the linearized equation for $P$. A sum of weighted
variances then gives a sharp inequality, with equality precisely when
the remaining eigenvalues coincide. For $\glow<\gamma<\gs$ a perturbation of $P$ gives a strictly
positive lower bound for the normalized linearized expression at
stationary points, uniformly on the admissible cone. In the critical case the maximum
principle yields a sharp
gradient estimate for bounded solutions and proves rigidity if the
maximum is attained.

The main difficulty in the critical case is to prove that $u$ attains
a finite maximum. Otherwise we can rescale about a suitable sequence
of points to obtain $U_{1,0}$ in the limit. We rescale again at the
first radius at which $r^{p-2}$ times the spherical maximum
reaches twice the limiting value of $r^{p-2}U_{1,0}(r)$ at infinity. The new limit has an
expansion $b|x|^{2-p}+c+o(1)$ at the origin. When the leading term
agrees with that of $U_{1,0}$ at infinity, the constant $c$ is positive.
Local uniform convergence alone gives no corresponding expansion for
the gradients. We use the linearized equation before passing to the
limit to estimate the radial derivative of the remainder from below.
Since the leading term is radial and decreasing, only the radial
derivative of the remainder enters the cross term in the gradient
quotient, with a negative coefficient. An interior gradient estimate
controls the quadratic term.

The rest of the paper is organized as follows.
In Section~\ref{sec:radial} we collect some properties of the operator,
discuss the radial equation and prove the estimates needed for
compactness. In Section~\ref{sec:pressure} we prove
Theorem~\ref{thm:main}\,\textup{(i)}. Section~\ref{sec:critical} deals
with bounded critical solutions. In Section~\ref{sec:neck} we complete
the proof of Theorem~\ref{thm:main}\,\textup{(ii)}.

\section{Preliminaries}\label{sec:radial}
Throughout the proofs we assume $3\le p<n$ and write
\[
 F=F_p,\qquad h=p-2,\qquad \ell=p-1,\qquad
 q=\frac np,\qquad \rho=\frac pn,\qquad \glow=\frac{p}{p-2}.
\]
In particular, $q>1$, $0<\rho<1$, and $\gs=\glow+2\rho/h$.

\subsection{Properties of the operator and the admissible cone}
The endomorphism induced by $A$ on $\bigwedge^p\R^n$ by acting
on one factor at a time and summing over the $p$ factors is linear
in $A$ and has eigenvalues $s_I$. Thus $\Pc$ is convex and the concavity
of the $N$th root of the determinant on positive definite matrices
implies that $F$ is concave on $\Pc$. It is homogeneous of degree one and strictly
elliptic there. At a diagonal matrix the derivative $a=DF(A)$ is diagonal, with
\begin{equation}\label{eq:weights}
 a_i=\frac FN\sum_{I\ni i}\frac1{s_I},\qquad
 F\le\tr A/n,\qquad T:=\tr a\ge1.
\end{equation}
The first inequality is the arithmetic-geometric mean inequality.
The second follows by applying the supporting plane inequality at $A$
to $I_n$ and using Euler's identity $DF(A):A=F(A)$.

For a fixed admissible $C^2$ solution, the image of a compact ball under
$-D^2u$ is contained in a compact set $\mathcal K\subset\Pc$. The function
\[
 \widetilde F(B)=\inf_{A\in\mathcal K}DF(A):B
\]
is concave and uniformly elliptic on the space of symmetric matrices,
and agrees with $F$ on $\mathcal K$. Thus $v=-u$ satisfies
$\widetilde F(D^2v)=(-v)^\gamma$ on the ball. The interior Evans--Krylov
estimate \cite{CC} and Schauder theory give $u\in C^\infty$ locally.
For a family of solutions we shall have to choose $\mathcal K$ uniformly.

Let $\sigma_k$ be the $k$th elementary symmetric polynomial and put
$\Gamma_k=\{\sigma_1>0,\ldots,\sigma_k>0\}$.
\begin{lemma}\label{lem:comparison}
If $1\le k\le n$ and $kp\le n$, then $\Pc\subset\Gamma_k$ and $F_p(A)^k\le\sigma_k(A)/\binom nk$ on
$\Pc$. When $kp=n$ and $n-1$ eigenvalues of $A$ coincide, equality holds.
\end{lemma}
\begin{proof}
Choose $k$ disjoint $p$-subsets $I_1,\ldots,I_k$ uniformly among all
ordered choices and set $Z=\prod_{\alpha=1}^k(s_{I_\alpha}/p)$.
Choosing one index independently and uniformly in each $I_\alpha$
gives a uniformly distributed $k$-subset. Averaging the product of
the corresponding eigenvalues, first for fixed $I_\alpha$ and then
over the $I_\alpha$, gives
\[
 \mathbb E Z=\binom nk^{-1}\sigma_k(A),\qquad
 \exp(\mathbb E\log Z)=F(A)^k.
\]
The second equality follows since every $I_\alpha$ is uniform among
$p$-subsets. The arithmetic-geometric mean inequality proves the claim.
Applying it for each $1\le j\le k$ gives $\Pc\subset\Gamma_k$.

If $n=pk$ and all but one of the eigenvalues coincide, $Z$ is
independent of the partition. The condition $kp\le n$ for cone
inclusion is sharp. Indeed, the spectrum $(-(p-1)+t,1,\ldots,1)$
with $t>0$ small belongs to $\Pc$ and satisfies
$\sigma_k/\binom nk=1-k(p-t)/n$.
\end{proof}

We will also use a lower bound that follows from admissibility alone.
For any $z\in\R^n$ and $K>0$, a positive admissible function on $\R^n$
satisfies
\begin{equation}\label{eq:tail}
 u(x)\ge (K/|x-z|)^h\min_{\partial B_K(z)}u,
 \quad |x-z|\ge K.
\end{equation}
Indeed, restrict $u$ to an affine $p$-plane through $z$ and $x$.
On the annulus $K<|x-z|<R$ in this plane, compare $u$ with the
radial harmonic function equal to $\min_{\partial B_K(z)}u$ at $K$ and
zero at $R$. Letting $R\to\infty$ gives \eqref{eq:tail}.

\subsection{Radial solutions and the critical exponent}\label{sec:radialode}
For a radial solution $u=u(r)$, put $w=-u'$. The tangential and radial eigenvalues of
$-D^2u$ are $w/r$ and $w'$. For $w>0$ the radial equation takes the form
\begin{equation}\label{eq:rad}
 F^q=(w/r)^{q-1}\frac{w'+\ell w/r}{p},\qquad
 (r^{n-q}w^q)'=n r^{n-1}u^{q\gamma}.
\end{equation}
Here $p/n$ is the proportion of $p$-subsets containing the radial index.
For a regular admissible radial solution the trace inequality in
\eqref{eq:weights} gives $w>0$ for $r>0$.

Following Clément, de Figueiredo and Mitidieri \cite{CDM},
we write the parameters in the flux equation as $\alpha_0=n-q$, $\beta_0=q-1$,
$\eta_0=n-1$. The weighted Sobolev exponent is
\[
 \frac{(\eta_0+1)(\beta_0+2)}{\alpha_0-\beta_0-1}
 =\frac{n(q+1)}{n-2q}=q\gs+1.
\]
The Bliss functions in \cite[(1.10)--(1.11)]{CDM} therefore have the
form $(a+br^2)^{-h/2}$. For clarity we verify the normalization in
\eqref{eq:bubble}. Put $s=M^{\gs-1}r^2/h$. For $U_{M,0}$ the two
types of normalized sums are
\[
 \frac{w}{r}=M^{\gs}(1+s)^{-p/2},\qquad
 \frac{w'+\ell w/r}{p}=M^{\gs}(1+s)^{-p/2-1}.
\]
Both are positive. Taking their geometric mean with weights $1-\rho$
and $\rho$ gives $F(-D^2U_{M,0})=U_{M,0}^{\gs}$ since $h\gs=p+2\rho$.

For completeness we give the radial argument for $\gamma>\gs$.

\begin{proposition}\label{prop:supercritical}
Let $\gamma>\gs$. For each $z\in\R^n$ and $M>0$ there is exactly one
positive admissible $C^2$ solution of \eqref{eq:main} in $\R^n$ that is
radial about $z$ and satisfies $u(z)=M$.
\end{proposition}
\begin{proof}
By translation we may take $z=0$. Let $m_0=q\gamma$ and $d_0=(n-2q)/(q+1)>0$. The
initial conditions $u(0)=M$ and $u'(0)=0$ give
\[
 u'(r)=-r\left(n\int_0^1 t^{n-1}u(rt)^{m_0}\dd t\right)^{1/q}.
\]
After integration from $0$ to $r$, the resulting map is a contraction
on $\{u\in C[0,R]:M/2\le u\le2M\}$ for small $R$. Indeed, the weighted
average stays in a compact subinterval of $(0,\infty)$ and the
Lipschitz constant of the map is $O(R^2)$. Write $I_0(r)=n\int_0^1 t^{n-1}u(rt)^{m_0}\dd t$.
The fixed point is $C^1$ with $u'=-rI_0^{1/q}$, so $I_0$ is $C^1$ up to zero and
\[
 u''=-I_0^{1/q}-(r/q)I_0^{1/q-1}I_0',\qquad
 \lim_{r\downarrow0}u''(r)=\lim_{r\downarrow0}u'(r)/r=-M^\gamma.
\]
This gives a $C^2$ radial extension with $-D^2u(0)=M^\gamma I_n$ and
hence admissibility at the origin. As long as $u>0$, \eqref{eq:rad} gives $w>0$ and
admissibility. The radial Pohozaev identity is
\begin{align*}
 \mathcal H(r)&=\frac q{q+1}r^{n-q+1}w^{q+1}
 +\frac n{m_0+1}r^nu^{m_0+1}-d_0u r^{n-q}w^q,\\
 \mathcal H'(r)&=n\left(\frac n{m_0+1}-d_0\right)r^{n-1}u^{m_0+1}.
\end{align*}
Indeed, the terms containing $u^{m_0}w$ cancel by \eqref{eq:rad},
and the coefficient of $r^{n-q}w^{q+1}$ is
$(2q-n)/(q+1)+d_0=0$. We have $\mathcal H(0)=0$, and
$n/(m_0+1)-d_0$ vanishes for $\gamma=\gs$ and is negative for
$\gamma>\gs$.

The integral formula gives $0<w(r)\le rM^\gamma$ while $u>0$.
Since $r^{n-q}w^q$ is increasing, $w$ stays away from zero near any
finite positive endpoint. The system for $(u,r^{n-q}w^q)$ is locally
Lipschitz for $r,u,w>0$. Thus a finite maximal interval of positivity
would end at a first zero of $u$. There $\mathcal H$ would be positive,
contrary to $\mathcal H'<0$. Uniqueness follows from the local construction and continuation. If $u_1(0)=1$, the solution of central height $M$ is
$M u_1(M^{(\gamma-1)/2}r)$.
\end{proof}

\subsection{Interior estimates and local compactness}\label{sec:est}
We shall use the first- and second-order interior estimates of Dinew
\cite[Theorems~2.1 and 3.1 in the preprint]{Dinew} for
$\mathcal M_p[v]=f(x,v)$. On the unit ball the gradient bound at the
center depends only on $n,p$, a bound for $|v|$ and a Lipschitz bound
for $f\ge0$. In particular, no positive lower bound for $f$ is needed
in this estimate. For the second-order estimate one needs
$f\ge f_0>0$ and a $p$-plurisubharmonic function $w$ with $w>v$ in the
domain and $w=v$ on its boundary. Taking the exponent in that estimate
to be two gives
\[
 (w-v)^2|D^2v|\le C,
\]
where $C$ depends on $n,p,f_0$, the bounds for $|Dv|,|Dw|$ and the
$C^{1,1}$ norm of $f$. For \eqref{eq:main} we apply these estimates to negative
multiples of $u$ after rescaling. In Section~\ref{sec:transfer} we
also use the gradient estimate after subtracting an affine function.

\begin{lemma}\label{lem:est}
Let $\glow\le\gamma\le\gs$ and let $u$ be a positive admissible entire
$C^2$ solution of \eqref{eq:main}. If $H=\sup_{B_s(x)}u$, then
\begin{equation}\label{eq:interior}
 |Du(x)|\le C(H/s+H^{(\gamma+1)/2}).
\end{equation}
Here $C$ depends only on $n,p,\gamma$. Assume that $u\le H_0$ in
$B_{4R}$. If $u(0)=1$, then, for all sufficiently large $R$,
\begin{equation}\label{eq:grad}
 |Du|\le C u^{1+1/h}\quad{\rm on }\,\, B_R,
\end{equation}
with $C=C(n,p,\gamma,H_0)$. This inequality holds on $\R^n$ for every
bounded entire solution, without normalization at the origin.

For each $a_0>0$, without any condition on $u(0)$, we also have
\begin{equation}\label{eq:hess}
 |D^2u(x)|\le C \quad\text{if } x\in B_R,\quad u(x)\ge a_0,\quad R\ge R_0,
\end{equation}
where $C$ and $R_0$ depend only on $n,p,\gamma,H_0,a_0$.
\end{lemma}
\begin{proof}
Set $\lambda=\min\{s,H^{-(\gamma-1)/2}\}$ and
$v(y)=-u(x+\lambda y)/H$. Then $-1\le v<0$ in $B_1$ and
\[
 \mathcal M_p[v]=[p\lambda^2 H^{\gamma-1}(-v)^\gamma]^N.
\]
The right-hand side has a uniform Lipschitz bound as a function of $v$
on $[-1,0]$. Indeed, $\lambda^2H^{\gamma-1}\le1$ and $N\gamma>1$.
For a global extension, replace $(-v)^{N\gamma}$ by
$\chi(v)(-v)_+^{N\gamma}$ with a nonnegative smooth cutoff equal to one
on $[-1,0]$ and supported in $(-2,1)$. The first-order estimate gives $|Du(x)|\le CH/\lambda$,
which proves \eqref{eq:interior}.

We next prove \eqref{eq:grad}. If $u(0)=1$, \eqref{eq:interior} yields
$u\ge1/2$ in a fixed ball about the origin. By \eqref{eq:tail},
$u(x)\ge c(1+|x|)^{-h}$.

Fix $x\in B_R$ and set $s=c_0u(x)^{-1/h}$. By the preceding lower bound
we can take $c_0$ so small that $s<R$. Choose $y\in B_s(x)$ maximizing
$\operatorname{dist}(y,\partial B_s(x))^h u(y)$, and write
$d=\operatorname{dist}(y,\partial B_s(x))$, $J=u(y)$. Then
$u\le2^h J$ in $B_{d/2}(y)$. For $z\in B_{d/4}(y)$, \eqref{eq:interior} on $B_{d/4}(z)$ gives
$|Du(z)|\le C(J/d+J^{(\gamma+1)/2})$. Integrating along segments from
$y$ yields $u\ge J/2$ on $B_{d'}(y)$, where
$d'=c_d\min\{d,J^{-(\gamma-1)/2}\}$ and $0<c_d<1/4$ is independent of
$c_0$. If $|x-y|\ge d'$, apply \eqref{eq:tail} at $x$ with center $y$
and radius $d'$. Otherwise $u(x)\ge J/2$. Since both $d'$ and $|x-y|$
are at most $s$, we obtain
\[
 c_0^h=s^hu(x)\ge \tfrac12 J(d')^h.
\]
If $d\ge J^{-(\gamma-1)/2}$, the right-hand side is at least
$\tfrac12 c_d^h J^{1-h(\gamma-1)/2}\ge \tfrac12 c_d^h H_0^{1-h(\gamma-1)/2}$, since
$\gamma\ge\glow$. Choosing $c_0$ smaller rules this out. We obtain
$d^hJ\le Cs^hu(x)$, whence $\sup_{B_{s/2}(x)}u\le Cu(x)$ by maximality.
Another application of \eqref{eq:interior} proves \eqref{eq:grad} since
$(\gamma+1)/2\ge1+1/h$ and $u\le H_0$. If the bound $H_0$ holds globally,
the argument works for every $s=c_0u(x)^{-1/h}$ and the initial lower
bound is unnecessary.

It remains to prove \eqref{eq:hess}. We construct the upper function
in the second-order estimate. Put $v=-u$, $v_\delta=v*\eta_\delta$,
where $\eta_\delta$ is a smooth radial mollifier supported in
$\overline B_\delta$ and positive in $B_\delta$. At a point $x\in B_R$
with $u(x)\ge a_0$, choose $0<\delta<1/2$ by \eqref{eq:interior} so that
$u\ge a_0/2$ in $B_\delta(x)$. Since $\Delta v\ge n(a_0/2)^\gamma$
there, the submean inequality applied to
$v-(a_0/2)^\gamma|\cdot-x|^2/2$ gives
\[
 v_\delta(x)-v(x)\ge \tfrac12(a_0/2)^\gamma
 \int |y|^2\eta_\delta(y)\dd y=:2g>0.
\]
At each point $y\in B_{4R-2}$ with $u(y)\ge g$, \eqref{eq:interior}
gives $u\ge g/2$ on $B_{r_g}(y)$ for a fixed $0<r_g<\delta$. Hence
\[
 F(D^2v_\delta(y))\ge(\eta_\delta*u^\gamma)(y)
 \ge(g/2)^\gamma\int_{B_{r_g}}\eta_\delta=:c_g>0,\qquad
 \|D^2v_\delta(y)\|_{\rm op}\le C H_0/\delta^2=:B_0.
\]
By convexity $D^2v_\delta(y)\in\Pc$. The product formula gives
\[
 \min_{|I|=p}s_I(D^2v_\delta(y))\ge
 \frac{(pc_g)^N}{(pB_0)^{N-1}}=:s_0.
\]
Fix $0<\tau<s_0/(4p)$. For $g<g'<3g/2$ put
\[
 w(y)=v_\delta(y)-g'-\tau|y-x|^2,\qquad
 L=((H_0+1)/\tau)^{1/2}.
\]
Take $R_0$ large enough that $\overline B_L(x)\subset B_{4R-2}$.
We have $w(x)-v(x)\ge g/2$, $w<v$ on $\partial B_L(x)$, and
$u\ge g$ wherever $w\ge v$ in this ball. On the closure of the component of
$\{w>v\}$ containing $x$, we have $D^2w=D^2v_\delta-2\tau I_n$, so
\[
 \min_{|I|=p}s_I(D^2w)
 =\min_{|I|=p}s_I(D^2v_\delta)-2p\tau
 \ge s_0-2p\tau>s_0/2.
\]
Thus $D^2w\in\Pc$ there. Choose $g'$ to
be a regular value of $v_\delta-v-\tau|\cdot-x|^2$ on this ball.
On the resulting domain, $w=v$ on the boundary and both gradients
are bounded independently of $x,R$. The function $(p(-v)^\gamma)^N$
on $[-H_0,-g]$ has a positive $C^{1,1}$ extension bounded away from
zero, with uniform bounds. For example, compose the power with a smooth map into
$[-2H_0,-g/2]$ equal to the identity on $[-H_0,-g]$ and constant
outside a larger interval. The regular level and the strict boundary
inequality give a smooth, relatively compact domain. The estimate
$|D^2v(x)|\le 4C/g^2$ now proves
\eqref{eq:hess}.
\end{proof}

We record the compactness consequence used below.

\begin{lemma}\label{lem:compact}
Fix $\glow\le\gamma\le\gs$. Let $u_j$ be positive admissible $C^2$ entire
solutions of \eqref{eq:main} with $\inf_j u_j(0)>0$ and $u_j\le H_0$
on $B_{R_j}$, where $R_j\to\infty$. A subsequence converges in
$C^\infty_{\mathrm{loc}}(\R^n)$ to a positive admissible entire solution.
\end{lemma}
\begin{proof}
The gradient estimate \eqref{eq:interior} gives a uniform positive lower
bound on a fixed ball about the origin. By \eqref{eq:tail}, each compact
set has a uniform positive lower bound. By Lemma~\ref{lem:est}, in particular \eqref{eq:hess}, the Hessians
are bounded there. The product formula and the lower bound for $u_j$
place $-D^2u_j$ in a fixed compact subset $\mathcal K$ of $\Pc$ on each such set.
The right-hand sides $u_j^\gamma$ are locally uniformly Lipschitz by
\eqref{eq:interior}. The interior Evans--Krylov estimate \cite{CC},
Schauder estimates, and a diagonal argument give the asserted convergence.
The lower bound and the inclusion in $\mathcal K$ pass to the limit.
\end{proof}

\Needspace{12\baselineskip}
\section{Subcritical nonexistence}\label{sec:pressure}
\subsection{The lower critical exponent for supersolutions}
We first show how far one can go by using only the differential inequality.
\begin{proposition}\label{prop:low}
There exists a positive admissible $u\in C^2(\R^n)$ satisfying
\[
 F(-D^2u)\ge u^\gamma\quad{\rm in }\,\, \R^n
\]
if and only if $\gamma>\glow=p/(p-2)$.
\end{proposition}
\begin{proof}
Suppose $\gamma\le\glow$ and let $u$ be such a supersolution.
Denote by $m(r)$ its spherical mean about the origin.
By \eqref{eq:weights}, $-\Delta u\ge n u^\gamma$ and $m(r)\le u(0)$.
For $\gamma\le0$ the function $t^\gamma$ is convex and nonincreasing.
Hence $-\Delta m\ge n m^\gamma\ge n u(0)^\gamma$, contradicting
positivity after integration.

For $0<\gamma<1$, \eqref{eq:weights} gives $-\Delta u^{1-\gamma}\ge n(1-\gamma)$,
which contradicts positivity by spherical averaging.

For $1\le\gamma\le\glow$ write $m(x)=\int_{O(n)}u(Rx)\dd\mu(R)$,
where $\mu$ is normalized Haar measure on $O(n)$. By concavity and
orthogonal invariance of $F$ and convexity of $t^\gamma$,
\[
 F(-D^2m(x))\ge\int_{O(n)} F(-R^T D^2u(Rx)R)\dd\mu(R)
 \ge\int_{O(n)}u(Rx)^\gamma\dd\mu(R)\ge m(x)^\gamma.
\] The trace inequality gives $m'<0$ on
$r>0$. Putting $H=r^\ell(-m')$ and $Z=H^q$, we obtain from \eqref{eq:rad}
\[
 Z'\ge n r^{n-1}m^{q\gamma},\qquad
 m(r)\ge\int_r^\infty H(r)t^{-\ell }\dd t=\frac{H(r)}{h r^h}.
\]
Here the second inequality follows from the monotonicity of $H$.
Thus $Z'\ge c r^{n-1-hq\gamma} Z^\gamma$. For $1<\gamma\le\glow$,
$n-1-hq\gamma\ge-1$, so integration of
$(Z^{1-\gamma})'\le-c(\gamma-1)r^{n-1-hq\gamma}$ gives a contradiction.
For $\gamma=1$ we have $Z'/Z\ge cr^{2q-1}$, whereas
$Z(r)\le(hm(0)r^h)^q$.

Conversely, if $\gamma>\glow$, set $\mu=2/(\gamma-1)<h$ and
$u(x)=A(1+|x|^2)^{-\mu/2}$. For $r=|x|$ the normalized tangential $p$-fold sum is
$A\mu(1+r^2)^{-(\mu+2)/2}$, and the normalized sum involving the radial direction
is this quantity multiplied by $1-(\mu+2)r^2/[p(1+r^2)]>0$.
Thus $u$ is admissible. Since $\mu\gamma=\mu+2$, we have
\begin{equation}\label{eq:supersol}
 \frac{F(-D^2u)}{u^\gamma}
 =\mu A^{1-\gamma}
  \left(1-\frac{\mu+2}{p}\frac{r^2}{1+r^2}\right)^\rho
 \ge\mu A^{1-\gamma}\left(\frac{h-\mu}{p}\right)^\rho.
\end{equation}
The last expression is at least one if $A>0$ is sufficiently small.
\end{proof}

\subsection{The auxiliary function and its linearization}
For $\glow<\gamma<\gs$, Proposition~\ref{prop:low} shows why the
equality in \eqref{eq:main} is essential. Let $\glow<\gamma\le\gs$. Eliminating $|x-z|$ from
\eqref{eq:bubble} and its gradient gives, for $U=U_{M,z}$,
\begin{equation}\label{eq:modelgradient}
 |DU|^2=h M^{2p/(nh)}U^{2+2/h}\bigl[1-(U/M)^{2/h}\bigr].
\end{equation}
For fixed $U>0$, the right-hand side increases strictly from zero to
infinity as $M$ increases from $U$ to infinity. We use this identity
to define an auxiliary function that equals $M$ on $U_{M,z}$ at the
critical exponent, and perturb it in the subcritical range.

Set $\beta=2/h$ and $\alpha=2\rho/h$. For $0<\kappa\le1$, define $P=P_\kappa(u,Du)\ge u$ implicitly by
\begin{equation}\label{eq:W}
 Y=|Du|^2=W(u,P),\qquad
 W(u,b)=\kappa h b^\alpha u^{\gamma+1-\alpha}
             \bigl(1-(u/b)^\beta\bigr).
\end{equation}
For fixed $u>0$, $W(u,u)=0$, $W(u,b)\to\infty$ as $b\to\infty$, and
\[
 W_b=\kappa h b^{\alpha-1}u^{\gamma+1-\alpha}
 \bigl[\alpha(1-(u/b)^\beta)+\beta(u/b)^\beta\bigr]>0.
\]
By the implicit function theorem $P_\kappa$ is a smooth function of
$(u,Y)$ for $u>0$, including $Y=0$. We write $P_\kappa[u]$ for this
function evaluated at $(u,|Du|^2)$. Formula \eqref{eq:W} is obtained by multiplying
the right-hand side of \eqref{eq:modelgradient}, with $U=u$ and $M=b$, by $\kappa
u^{\gamma-\gs}$.

For comparison with the classical Lane--Emden equation, take $\gamma=\gs$, $\kappa=1$,
and write $v=u^{-2/h}$ and $S=P_1^{2/h}$. Substituting
$|Dv|^2=(4/h^2)u^{-2-4/h}|Du|^2$ in \eqref{eq:W} gives
\[
 v=S^{-1}+\tfrac h4 S^{-\rho}|Dv|^2.
\]
This algebraic identity extends to $p=n$, where $\rho=1$ and $-\Delta u=nu^{1+4/h}$.
Differentiating $v$ gives $\Delta v=(2n/h)S$. In the normalization $-\Delta\widetilde
u=\widetilde u^{\gs}$ of Ciraolo, Farina and Polvara \cite[Section~2]{CFP}, the solution is
$\widetilde u=n^{h/4}u$ and $\widetilde v=\widetilde u^{-2/h}=v/\sqrt n$. Their
$P$-function is thus $\Delta\widetilde v=(2\sqrt n/h)P_1^{2/h}$.

For $3\le p<n$, put $A=-D^2u$, $a=DF(A)$ and $\LL=a^{ij}\partial_{ij}$, with summation over repeated indices.
When evaluated at $A$ we write $F=F(A)=u^\gamma$. The notation $a(v,w)$ denotes the
bilinear form defined by $a$, and $t=W_u/2$ is computed with the second argument
fixed. Where $Y>0$ put $e=Du/\sqrt Y$. Differentiating \eqref{eq:main} gives
$\LL u_k=-\gamma u^{\gamma-1}u_k$. Hence
$\LL Y=2\tr(aA^2)-2\gamma FY/u$. Applying the chain rule to
\eqref{eq:W}, we obtain
\begin{align}
 (A+tI_n)Du&=-W_b DP/2,\label{eq:first}\\
 W_b\LL P&=\Gg-2W_{ub}a(Du,DP)-W_{bb}a(DP,DP),\label{eq:bochner}\\
 \Gg&=2\tr(aA^2)-W_{uu}a(Du,Du)+F(2t-2\gamma Y/u).\label{eq:G}
\end{align}
For $Y>0$ we have $a(Du,Du)=Y a(e,e)$. At a stationary point of $P_\kappa$ with $Y>0$, $e$
is an eigenvector of $A$ with eigenvalue $-t$.

\subsection{A spectral inequality on the admissible cone}
The following lemma estimates the two terms of \eqref{eq:G} which
involve $DF(A)$. Here $-\theta$ is an eigenvalue of
$A/F(A)$. The number $d$ is chosen so that the matrix with spectrum
$(-\theta,(d+\theta)/\ell,\ldots,(d+\theta)/\ell)$ has $F=1$.
\begin{lemma}\label{lem:spectral}
Work in an orthonormal eigenbasis of $A\in\Pc$ and fix an index $j$. Write $a_j$ as in
\eqref{eq:weights}. Let $\theta=-\lambda_j/F(A)$, $J\in\R$, and let
$d=d(\theta)>\max(0,-\theta)$ solve
\begin{equation}\label{eq:d}
 d^\rho\bigl((d+\theta)/\ell \bigr)^{1-\rho}=p^\rho.
\end{equation}
Write $C_0=2p\theta^2/\ell -J$. If $C_0\ge0$, with $\rho C_0\le2d^2/\ell$ when $\theta<0$, then
\begin{equation}\label{eq:spec}
 2\tr(aA^2)/F^2-Ja_j\ \ge g(\theta,J):=\frac2\ell \{d+(1+\rho)\theta\}+\frac{\rho C_0}{d}.
\end{equation}
Equality holds if and only if all eigenvalues with index different from $j$ coincide.
\end{lemma}
\begin{proof}
The left-hand side of \eqref{eq:d} is strictly increasing from zero
to infinity on the indicated interval, so $d$ is well defined.
Let $D$ be the arithmetic mean of $s_I/F$ over $I\ni j$. The mean over $I\not\ni j$ is
$p(D+\theta)/\ell$. Taking arithmetic means within each class gives
\[
 p\le D^\rho\left(\frac{p(D+\theta)}{\ell}\right)^{1-\rho},
 \qquad D\ge d,\qquad
 a_j=\rho\,\av_{I\ni j}\frac{F}{s_I}\ge\frac{\rho}{D}.
\]
Put $K_I=I\setminus\{j\}$ if $j\in I$, and
$K_I=I$ otherwise. Write $\bar\lambda_{K_I}$ for the eigenvalue mean on $K_I$.
Subtracting the mean in each $K_I$ gives
\[
 \sum_{i\in I}\lambda_i^2
 =\sum_{i\in K_I}(\lambda_i-\bar\lambda_{K_I})^2+
 \begin{cases}
 \lambda_j^2+(s_I-\lambda_j)^2/\ell,& j\in I,\\
 s_I^2/p,& j\notin I.
 \end{cases}
\]
Substituting into
\[
 \frac{2\tr(aA^2)}{F^2}
 =\frac{2}{NF}\sum_{|I|=p}\frac{1}{s_I}\sum_{i\in I}\lambda_i^2
\]
and averaging over the two classes, we obtain
\begin{align}
 \frac{2\tr(aA^2)}{F^2}-Ja_j
 &=\frac2\ell [D+(1+\rho)\theta]+C_0a_j+\mathcal V_j,\label{eq:variance}\\
 \mathcal V_j&=\frac{2}{NF}\sum_{|I|=p}\frac{1}{s_I}
       \sum_{i\in K_I}(\lambda_i-\bar\lambda_{K_I})^2\ge0.\nonumber
\end{align}

If $\theta\ge0$, let $g_1$ be the geometric mean of the normalized sums
$x_K=s_{\{j\}\cup K}/F$ over all $K\subset\{1,\ldots,n\}\setminus\{j\}$
with $|K|=\ell$. For every $p$-subset $T_0$ excluding $j$,
\[
 s_{T_0}/F=\frac p \ell \Bigl(\theta+\av_{K\subset T_0,\ |K|=\ell }x_K\Bigr).
\]
Write $z_{T_0}$ for the inner average. Each $z_{T_0}$
dominates the geometric mean over the $\ell$-subsets of $T_0$. Since
each $K$ occurs equally often,
$\av_{T_0}\log z_{T_0}\ge\av_K\log x_K=\log g_1$.
Writing $\operatorname{GM}$ for the geometric mean, concavity and
homogeneity on the nonnegative orthant yield
\[
 \operatorname{GM}_{T_0}(s_{T_0}/F)
 =\frac p\ell\operatorname{GM}_{T_0}(\theta+z_{T_0})
 \ge\frac p\ell(\theta+\operatorname{GM}_{T_0}z_{T_0})
 \ge\frac p\ell(\theta+g_1).
\] Combining the two classes gives
\[
 p\ge g_1^\rho\left(\frac{p(\theta+g_1)}{\ell}\right)^{1-\rho}.
\]
Consequently $g_1\le d$ and $a_j\ge\rho/g_1\ge\rho/d$.

If $\theta<0$, we use $a_j\ge\rho/D$ together with
\[
 \frac{\mathrm d}{\mathrm d D}\left(\frac{2D}{\ell}+\frac{\rho C_0}{D}\right)
 =\frac2\ell-\frac{\rho C_0}{D^2}\ge0,\quad D\ge d.
\]

In either case the difference between the two sides of \eqref{eq:spec} is at least
$\mathcal V_j$. Equality therefore forces $\mathcal V_j=0$. Any two indices other than
$j$ belong to some $p$-subset omitting $j$, since $2\le p\le n-1$. Their eigenvalues
must agree by \eqref{eq:variance}. Conversely, the normalized spectrum
$(-\theta,(d+\theta)/\ell,\ldots,(d+\theta)/\ell)$ gives equality in every step by
\eqref{eq:d}.
\end{proof}

\subsection{Strict positivity below the critical exponent}
\begin{proposition}\label{prop:sign}
Suppose $\glow<\gamma<\gs$. There are constants $0<\kappa<1$ and
$c=c(n,p,\gamma)>0$, depending only on $n,p,\gamma$, such that
$\Gg\ge cF^2$ at every stationary point of $P_\kappa$.
If $\gamma=\gs$ and $\kappa=1$, then $\Gg\ge0$ at every stationary
point of $P_1$. At such a point with $Du\ne0$, equality holds if and
only if $A$ is scalar on $(Du)^\perp$.
\end{proposition}
\begin{proof}
\emph{Step 1. Reduction to a scalar inequality.} Suppose $Y>0$ and $DP_\kappa=0$. By
\eqref{eq:first}, $Ae=-te$. For $\theta=t/F$ and $J=W_{uu}Y/F^2$,
Lemma~\ref{lem:spectral} reduces the estimate to the case of equal transverse
eigenvalues once its sign conditions are verified. Write
\[
 \eps=\gs-\gamma,\quad s=(P/u)^\beta-1,\quad L=\kappa(1+s)^{\rho-1},
 \quad X=(2\ell -h\eps)s,\quad m=d/L,\quad \xi=m-p.
\]
Differentiating \eqref{eq:W} at fixed $b$ and substituting $d=Lm$
in \eqref{eq:d} give
\begin{align}
 Y/(uF)&=h L s,\qquad \theta=L(X/2-1),\nonumber\\
 \widehat C:= C_0/L^2
 &=\{p(X+2)+(h\eps s/2)(hX+4-2h)\}/\ell,\label{eq:C}\\
 (m/p)^{\rho/(1-\rho)}(1+\xi/\ell +X/(2\ell))
 &=(1+s)\kappa^{-1/(1-\rho)}.\label{eq:m}
\end{align}
To verify \eqref{eq:C}, put $D_0=2+2/h-\eps$. At fixed $b$ we have
$J/L^2=h^2s[D_0(D_0-1)(1+s)-(D_0+\beta)(D_0+\beta-1)]$. Substitution into
$C_0=2p\theta^2/\ell -J$ gives the formula.

Since $0\le h\eps\le2\rho$ one has $X\ge2h s$ and $m\ge p$. Indeed, the left-hand side
of \eqref{eq:m} increases with
$m$ on $m+X/2-1>0$ and at $m=p$ equals $1+X/(2\ell)\le1+s$. The possible negative
contribution to $\ell\widehat C$ is bounded in absolute value by $h^2\eps s\le2h s$,
so $C_0\ge0$. For $\theta<0$, $X<2$ implies $s<1/h$ and
$\ell\widehat C\le4p+4/h\le2p^2\le2m^2$. Here
$hX+4-2h\le4$ and $h\eps s/2\le\rho s<1/h$.
Multiplication by $\rho L^2/\ell$ gives $\rho C_0\le2\rho d^2/\ell\le2d^2/\ell$.

The right side of \eqref{eq:spec} plus $2\theta-2\gamma Y/(uF)$ is $L E$, where
\begin{equation}\label{eq:E}
 E=\frac2\ell \{m+(p+\rho)(X/2-1)\}
       +\frac{\rho\widehat C}{m}-2\gamma h s.
\end{equation}
Using \eqref{eq:C} and $p=h+2$, expansion gives
\begin{align}
 \frac{\ell m}{2}E &=\eps s A_0+B_0\xi+\xi^2,\label{eq:N}\\
 A_0&=\frac h2[ph-(3h+2)\rho]+\frac{\rho h^2 X}{4},\qquad
 B_0=p-\rho-\rho \ell s+\frac{h(h-\rho)}2\eps s.\nonumber
\end{align}
For $\kappa=1$, the first factor on the left of \eqref{eq:m} is
at least one. Thus $0\le\xi\le\ell s-X/2=h\eps s/2$.
In particular, $\kappa=1$ and $\eps=0$ give $\xi=E=0$.

\emph{Step 2. Positivity for $\kappa=1$ and $s>0$.} Let $\eps>0$. If $h\ge2$, then
$A_0>0$ since $ph\ge3h+2$ and $\rho<1$. For $B_0<0$ use the upper bound on $\xi$ and
the identity
\[
 A_0+h B_0/2=\tfrac12 h \ell (p-3\rho)+\tfrac12\rho h \ell (h-1)s
                         +\tfrac14 h^2(h-\ell \rho)\eps s.
\]
The constant term is positive. If $h-\ell\rho<0$, using
$h\eps\le2\rho$ bounds the sum of the two terms containing $s$ from below by
\[
 \tfrac12\rho h s\bigl[\ell(h-1)+h-\ell\rho\bigr]
 =\tfrac12\rho h s\bigl[h^2-2+\ell(1-\rho)\bigr]>0.
\]
Hence $\eps s A_0+B_0\xi>0$ also when $B_0<0$.

It remains to consider $p=3$, $h=1$, $X=(4-\eps)s$. Now
\[
 A_0=(3-5\rho)/2+\rho X/4,\qquad B_0=3-\rho-2\rho s+(1-\rho)\eps s/2.
\]
If $n\ge6$, then $\rho\le1/2$. We have $A_0>0$ and
$A_0+B_0/2=3(1-\rho)+(1-2\rho)\eps s/4>0$. Thus the preceding
argument applies.

For $n=4,5$ put $\lambda=\rho/(1-\rho)\ge1$. The exact equation
\[
 \eps s/2=\xi+2(1+s)\{1-(1+\xi/3)^{-\lambda}\}
\]
and $1-(1+t)^{-\lambda}\le\lambda t$ give a lower bound on $\xi$.
For the upper bound, use $(1+t)^\lambda\ge1+\lambda t$ in \eqref{eq:m}
and discard the nonnegative quadratic term. The two bounds are
\begin{equation}\label{eq:twosided}
 \frac{\eps s}{2[1+(2\lambda/3)(1+s)]}\le\xi\le
 \frac{\eps s}{2[1+(2\lambda/3)(1+X/4)]}.
\end{equation}
For $n=4$ and $B_0\ge0$, the lower bound in \eqref{eq:twosided} reduces the assertion to
\[
 2(3+2s)A_0+B_0=(3/2-\eps)s+3Xs/4>0
\]
since $\eps\le3/2$. For $B_0<0$, the upper bound gives
$(6+X)A_0+B_0=(3/2-5\eps/8)s+3X^2/16>0$.
For $n=5$ and $B_0\ge0$ the conclusion follows from $A_0=3X/20>0$. For $B_0<0$ the upper bound gives
$(4+X/2)A_0+B_0=12/5+(6/5-2\eps/5)s+3X^2/40>0$, since $\eps\le6/5$.

\emph{Step 3. A uniform lower bound.} Fix $\glow<\gamma<\gs$. We choose $\kappa<1$
independently of $s$. Decreasing $\kappa$ increases $\xi$. Near $s=0$, $B_0>0$, so the
right side of \eqref{eq:N} increases, and at $s=0$ it becomes strictly positive. Choose
$s_0>0$ with $B_0>0$ on $[0,s_0]$. For $\kappa\in[1/2,1]$ the second
factor on the left of \eqref{eq:m} is at least $c(1+s)$, so $m$ and
$\xi$ are uniformly bounded. Consequently
\[
 \eps s A_0+B_0\xi+\xi^2
 =\frac{\eps\rho h^2(2\ell-h\eps)}4s^2+O(1+s)
\]
uniformly in this range of $\kappa$. Fix $s_1>s_0$ so that the
expression is positive for $s\ge s_1$. Its minimum on $[s_0,s_1]$
is positive at $\kappa=1$. By continuity a single $\kappa<1$ close
enough to one gives positivity on all three intervals.

At $Y=0$ one has $P=u$ and $t=-\kappa F$. Summing $\sum_{i\in I}\lambda_i^2\ge
s_I^2/p$ with weights $F/(Ns_I)$ gives
$\tr(aA^2)\ge F\tr A/n\ge F^2$. Equality throughout requires $A=FI_n$ (use equality of
the eigenvalues in every $p$-subset). Thus $\Gg\ge2(1-\kappa)F^2$ at $Y=0$.

For the chosen subcritical $\kappa$, the continuous scalar function $L E$ on
$[0,\infty)$ is strictly positive also at $s=0$ by \eqref{eq:N}. For large $s$, $p\le
m\le C$ and \eqref{eq:N} give $LE\ge c\eps s^{1+\rho}$. Hence the smaller of
$2(1-\kappa)$ and $\inf_{s\ge0}L E$ is a positive constant depending only on the fixed
parameters. At the critical exponent $LE=0$. For $Du\ne0$ the equality statement now
follows from Lemma~\ref{lem:spectral} with the distinguished eigenvector $Du/|Du|$.
\end{proof}

\subsection{Proof of subcritical nonexistence}
\begin{proof}[Proof of Theorem~\ref{thm:main}\,\textup{(i)}]
By Proposition~\ref{prop:low} it suffices to consider $\glow<\gamma<\gs$.
For $M>0$ and $z\in\R^n$, the dilation
$u(x)\mapsto M^{-1}u(z+M^{-(\gamma-1)/2}x)$ preserves \eqref{eq:main}
by the homogeneity of $F$. Suppose that $u$ is a positive admissible entire solution
and put $s_\gamma=(\gamma-1)/2$. In $B_j(0)$ choose $y_j$ maximizing
$(j-|y|)u(y)^{s_\gamma}$. Set $M_j=u(y_j)$, $S_j=(j-|y_j|)M_j^{s_\gamma}$, and
$v_j(x)=M_j^{-1}u(y_j+M_j^{-s_\gamma}x)$. Comparison with the value at the origin
shows that $S_j\ge j u(0)^{s_\gamma}\to\infty$. Maximality gives
\[
 v_j(0)=1,\qquad v_j(x)\le (1-|x|/S_j)^{-1/s_\gamma},\quad |x|<S_j.
\]
On $B_{S_j/2}$ the functions $v_j$ are uniformly bounded. By Lemma~\ref{lem:compact},
a subsequence converges locally smoothly to a positive entire solution $v$ with
$v(0)=1$ and $v\le1$.

Let $P=P_\kappa[v]$ with $\kappa$ as in Proposition~\ref{prop:sign}. At points where
$P\ge2v$, equations \eqref{eq:W} and \eqref{eq:grad} give $P^\alpha\le C
v^{\gs-\gamma}$, since $\gs+1-\alpha=2+2/h$. At all other points $P<2v$. Consequently
$1\le S:=\sup P<\infty$, and $v(x_i)$ is bounded away from zero along any sequence
such that $P(x_i)\to S$. Applying Lemma~\ref{lem:compact} to the translates
$v(x_i+\cdot)$ gives a positive entire limit $w$ with $P_\kappa[w](0)=S$ and
$P_\kappa[w]\le S$. At the origin $DP_\kappa[w]=0$ and $\LL P_\kappa[w]\le0$. By
\eqref{eq:bochner} and Proposition~\ref{prop:sign},
\[
 0\ge W_b\LL P_\kappa[w]=\Gg\ge c_{n,p,\gamma}\,w(0)^{2\gamma}>0.
\]
This proves the assertion.
\end{proof}

\Needspace{7\baselineskip}
\section{A sharp gradient estimate at the critical exponent}\label{sec:critical}
Throughout this section $\gamma=\gs$, $\kappa=1$ and $P=P_1$. Our aim is to prove
$P\le\sup_{\R^n}u$ for a bounded solution. We first justify the maximum
principle at points where the direction of the gradient may be undefined.

\subsection{The strong maximum principle}
\begin{lemma}\label{lem:localmax}
On every compact ball there is a finite $C$ such that
\begin{equation}\label{eq:localmax}
 \LL P\ge-C|DP|.
\end{equation}
Hence $P$ satisfies the strong maximum principle and its maximum on every closed ball
is attained on the boundary.
\end{lemma}
\begin{proof}
Near a point where $DP\ne0$, the ratio $\LL P/|DP|$ is continuous. Consider a point
with $DP=0$ and $Y>0$. In a neighborhood write $\Pi=I_n-e\otimes e$,
$A'=\Pi A\Pi-t e\otimes e$. By \eqref{eq:first},
$|A'-A|\le C|DP|$. At the point in question $A'=A$ and
$DF(A):\Pi>0$. Thus by the implicit function theorem there is a scalar
$\mu$ such that
\[
 \widehat A=A'+\mu\Pi\in\Pc,\qquad F(\widehat A)=F(A),
 \qquad |\mu|\le C|DP|.
\]
The last bound follows from the mean value theorem. Since
$\widehat A e=-te$, the algebraic estimate in the proof of
Proposition~\ref{prop:sign} gives $\Gg\ge0$ with $A$ replaced by
$\widehat A$ and $u,Du,P$ unchanged. Smooth dependence on the matrix
then gives $\Gg\ge-C|DP|$ at $A$. Both terms involving $DP$ in \eqref{eq:bochner} are locally
$O(|DP|)$, and $W_b$ has a positive local lower bound. This gives
\eqref{eq:localmax}.

If $Y=0$ and $A\ne FI_n$, the strict inequality $\tr(aA^2)>F^2$ in the proof of
Proposition~\ref{prop:sign} gives $\Gg>0$ in a neighborhood.

It remains to consider a neighborhood of a point with $Y=0$ and
$A=FI_n$. Put $\theta_i=-\lambda_i/F$, $\theta_0=t/F$ and $J=W_{uu}Y/F^2$. Then
$\theta_i$ is near $-1$, $\theta_0+1=O(Y)$ and $J=O(Y)$. At $(\theta,J)=(-1,0)$ we have $d=p$ and
$0<\rho C_0=2\rho p/\ell<2p^2/\ell$. Thus
Lemma~\ref{lem:spectral} applies to every $\theta_i$ in a common neighborhood. We first verify a local convexity property of $g$. For $J=0$,
$g(\theta,0)$ is realized by the normalized axial matrix
$A_\theta=\operatorname{diag}(-\theta,(d+\theta)/\ell,\ldots,(d+\theta)/\ell)$, so
\[
 g(\theta,0)\ge 2\tr A_\theta/n\ge2,\qquad g(-1,0)=2.
\]
In particular $g_\theta(-1,0)=0$. Differentiating the logarithm of \eqref{eq:d} twice, we get
\[
 \left(\frac{\rho}{d}+\frac{1-\rho}{d+\theta}\right)d''
 =\rho\left(\frac{d'}{d}\right)^2+
 (1-\rho)\left(\frac{d'+1}{d+\theta}\right)^2>0.
\]
Since $g(\theta,0)-2\tr A_\theta/n$ has a minimum at $-1$, we obtain
$g_{\theta\theta}(-1,0)\ge2(n-1)d''(-1)/(n\ell)>0$. Thus $g(\cdot,J)$ has a
supporting tangent at $\theta_0$ in this neighborhood, of slope $O(Y)$.
For $Y>0$ let $\{e_i\}$ be an orthonormal eigenbasis of $A$.
Multiplying \eqref{eq:spec} by $\omega_i=(e\cdot e_i)^2$ and summing gives
\[
 \frac{2\tr(aA^2)}{F^2}-Ja(e,e)
 \ge g(\theta_0,J)+g_\theta(\theta_0,J)\sum_i\omega_i(\theta_i-\theta_0).
\]
The sum on the right is $-e\cdot(A+tI_n)e/F$. Since $F$ is bounded
away from zero locally, \eqref{eq:first} bounds the absolute value of
the linear term by $CY|(A+tI_n)e|\le C\sqrt Y|DP|$. The value at $\theta_0$ cancels
$2\theta_0-2\gamma Y/(uF)$ exactly by \eqref{eq:E}--\eqref{eq:N} at $\eps=0$.
Equations \eqref{eq:G} and \eqref{eq:bochner} now give \eqref{eq:localmax}, also
at $Y=0$, where $DP=0$ by differentiation of \eqref{eq:W} and
$\Gg\ge0$ by Proposition~\ref{prop:sign}. A finite covering gives a common $C$ on each compact ball,
where $\LL$ is uniformly elliptic. Take the drift to be $C DP/|DP|$ where $DP\ne0$ and zero
otherwise. The strong maximum principle applies with this bounded drift.
\end{proof}

\subsection{Bounded solutions and normalized maxima}
\begin{proposition}\label{prop:bounded}
Suppose that $u$ is a bounded positive admissible entire solution and let $M=\sup u$.
Then $P\le M$, or equivalently,
\begin{equation}\label{eq:sharp}
 |Du|^2\le h M^\alpha u^{2+2/h}\bigl[1-(u/M)^\beta\bigr].
\end{equation}
If $u(z)=M$ for some $z$, then $u=U_{M,z}$.
\end{proposition}
\begin{proof}
\emph{Step 1. A weighted maximum.}
For $v(x)=M^{-1}u(M^{-(\gs-1)/2}x)$, \eqref{eq:W} gives
$P[v](x)=M^{-1}P[u](M^{-(\gs-1)/2}x)$. We may thus assume $M=1$. By
\eqref{eq:grad} and \eqref{eq:W}, $P^\alpha\le C$ wherever $P\ge2u$.
Elsewhere $P<2u\le2$, so $S=\sup_{\R^n}P[u]$ is finite.
The values of $u$ along a maximizing sequence for $P[u]$ may tend to
zero. For $\nu>0$ set
\[
 S_\nu=\sup_{\R^n}u^\nu P[u].
\]
Along a maximizing sequence for $S_\nu$ we eventually have
$u\ge(S_\nu/(2S))^{1/\nu}$. Translating along this sequence and
applying Lemma~\ref{lem:compact} gives a solution $u_\nu$ satisfying
\[
 0<u_\nu\le1,\qquad P[u_\nu]\le S,\qquad
 u_\nu^\nu P[u_\nu]\le S_\nu=u_\nu(0)^\nu P[u_\nu](0).
\]
We next bound $\tau=(u_\nu(0)/P[u_\nu](0))^\beta$ away from zero
uniformly for small $\nu$.

\emph{Step 2. A uniform bound at the weighted maximum.}
In this step write $u=u_\nu$ and $P=P[u_\nu]$. With
$\widetilde W(u,b)=W(u,bu^{-\nu})$ we have
$Y=\widetilde W(u,u^\nu P)$. Thus \eqref{eq:first}--\eqref{eq:G}
apply to $u^\nu P$ with $W$ replaced by $\widetilde W$. We evaluate
these identities at the origin, taking partial derivatives in $u$
with $b$ fixed. For $\tau<1$ put $M_0=2+2/h$,
$M_\nu=M_0-\alpha\nu$, $B_\nu=M_0+\beta+(\beta-\alpha)\nu$. Set $\theta_\nu=\widetilde
W_u/(2F)$ and
$J_\nu=\widetilde W_{uu}Y/F^2$. Differentiation yields
\begin{align*}
 \theta_\nu&=\tfrac h2 \tau^{-\rho}(M_\nu-B_\nu \tau),\\
 J_\nu&=h^2\tau^{-2\rho}(1-\tau)
       [M_\nu(M_\nu-1)-B_\nu(B_\nu-1)\tau].
\end{align*}
Write $C_\nu=2p\theta_\nu^2/\ell-J_\nu$. For the comparison with $\nu=0$
we keep $u$ and $P$ fixed, so $\tau$ and $Y/(uF)=h\tau^{-\rho}(1-\tau)$
are unchanged. For small $\tau$ both $\theta_0$ and $\theta_\nu$ are
positive. The expression $\tau^{2\rho}C_\nu$ is a polynomial in $\tau$
and $\nu$. Since $M_0=2\ell/h$, its constant term in $\tau$ is
$h^2 M_\nu(1-hM_\nu/(2\ell))=h^2\alpha\nu(1-\alpha\nu/M_0)$.
Hence the difference factors as
\[
 \tau^{2\rho}(C_\nu-C_0)
 =\nu\bigl[h^2\alpha(1-\alpha\nu/M_0)+\tau R(\tau,\nu)\bigr],
\]
where $R$ is a polynomial. Thus $C_\nu-C_0\ge c\nu\tau^{-2\rho}$ for all
sufficiently small positive $\tau$ and $\nu$, with $c$ independent of
both parameters. Moreover, $0\le C_0\le C\tau^{1-2\rho}$ by \eqref{eq:C}.

Write $d_\nu=d(\theta_\nu)$. At $\nu=0$ we have
$d_0=p\tau^{1-\rho}$ by \eqref{eq:m}. Differentiating \eqref{eq:d}
and subtracting the formulas for $\theta_\nu$ and $\theta_0$ give
\[
 (\log d)'=-\frac{1-\rho}{d+\rho\theta},\qquad
 \theta_\nu-\theta_0=-\tfrac12 h\nu\tau^{-\rho}
 [\alpha+(\beta-\alpha)\tau].
\]
For sufficiently small $\nu$ and $\tau$ we have
$\theta_0\ge\theta_\nu\ge c\tau^{-\rho}$. Integrating on this interval
gives $0\le\log(d_\nu/d_0)\le C\tau^\rho|\theta_\nu-\theta_0|\le C\nu$.
Hence $d_\nu=d_0(1+O(\nu))$ uniformly as $\tau\downarrow0$.

By \eqref{eq:E}--\eqref{eq:N},
$g(\theta_0,J_0)+2\theta_0-2\gamma Y/(uF)=0$. In comparing this
expression with its value at $\nu>0$, the decisive term is
\[
 \rho\left(\frac{C_\nu}{d_\nu}-\frac{C_0}{d_0}\right)
 =\frac{\rho(C_\nu-C_0)}{d_\nu}
   +\rho C_0\frac{d_0-d_\nu}{d_\nu d_0}
 \ge c\nu \tau^{-1-\rho}-C\nu \tau^{-\rho}.
\]
The changes in $d$ and in the terms linear in $\theta$ are
$O(\nu\tau^{-\rho})$.
Hence, for $0<\tau<\tau_1$ and $0<\nu\le\nu_0$,
\[
 g(\theta_\nu,J_\nu)+2\theta_\nu-\frac{2\gamma Y}{uF}
 \ge \nu\tau^{-1-\rho}(c-C\tau),
\]
where $c,C,\tau_1>0$ are independent of $\nu$. Taking
$\tau_0=\min\{1/2,\tau_1,c/(2C)\}$ makes this bound strictly positive for
$0<\tau<\tau_0$. At the weighted maximum,
$D(u^\nu P)=0$, $\LL(u^\nu P)\le0$ and $\widetilde W_b=u^{-\nu}W_b>0$. Since
$\tau<\tau_0<1$ implies $Y>0$, \eqref{eq:first} for $\widetilde W$
gives $Ae=-F\theta_\nu e$. Since $\theta_\nu>0$ and $C_\nu>0$ in this range,
Lemma~\ref{lem:spectral} and \eqref{eq:bochner} would give
\[
 0\ge\frac{\widetilde W_b}{F^2}\LL(u^\nu P)
 \ge g(\theta_\nu,J_\nu)+2\theta_\nu-\frac{2\gamma Y}{uF}>0.
\]
Thus $\tau\ge\tau_0$ at the weighted maximum.

\emph{Step 3. Passage to the limit and rigidity.}
Suppose $S>1$. Since $u\le1$ for the original normalized solution,
$S_\nu\le S$. For each fixed $x$,
$\liminf_{\nu\downarrow0} S_\nu\ge P[u](x)$, so $S_\nu\to S$.
Steps 1 and 2 give
\[
 S_\nu\le P[u_\nu](0)\le S,\qquad
 u_\nu(0)\ge \tau_0^{1/\beta}S_\nu.
\]
By Lemma~\ref{lem:compact}, along a sequence $\nu\downarrow0$ the
functions $u_\nu$ converge locally smoothly to a solution $w$ with
$0<w\le1$ and $P[w]\le S=P[w](0)$. Lemma~\ref{lem:localmax}
then gives $P[w]\equiv S$.

By \eqref{eq:W}, the positive smooth function $\sqrt{(S/w)^\beta-1}$ then has constant
gradient length $S^{(\gs-1)/2}/\sqrt h$. The unit vector field in the direction of its
negative gradient is smooth and bounded on $\R^n$. Its forward integral curves exist
for all time and decrease a positive function at a fixed positive speed, a
contradiction. This proves $P\le1$, and dilation gives $P\le M$ in general.

Suppose now that $u(z)=M$. By \eqref{eq:sharp}, for every $\eps>0$,
\[
 \left|D\sqrt{(M/u)^\beta-1+\eps}\right|
 \le \frac{M^{(\gs-1)/2}}{\sqrt h}.
\]
Integrating along the segment from $z$ to $x$ and letting
$\eps\downarrow0$, we obtain
\[
 \sqrt{(M/u(x))^\beta-1}\le \frac{M^{(\gs-1)/2}}{\sqrt h}|x-z|.
\]
Thus $u\ge U_{M,z}$, with equality at $z$. Writing $U=U_{M,z}$, we obtain
\[
 -a_*^{ij}\partial_{ij}(u-U)=u^{\gs}-U^{\gs}\ge0,\qquad
 a_*=\int_0^1 DF\bigl(-(1-t)D^2U-tD^2u\bigr)\dd t.
\]
By convexity of $\Pc$ the segment lies in $\Pc$, so $a_*$ is locally uniformly
elliptic. The strong minimum principle gives $u=U$.
\end{proof}

\begin{lemma}\label{lem:peaks}
Let $v_j$ be positive admissible entire solutions at $\gamma=\gs$, with $v_j(0)=1$.
Suppose $v_j\le C$ on $B_{R_j}$, $R_j\to\infty$, and $\limsup_j\sup_{B_K}v_j\le1$ for
each fixed $K$. Then $v_j\to U_{1,0}$ smoothly on compact subsets of $\R^n$.
\end{lemma}
\begin{proof}
By Lemma~\ref{lem:compact}, every subsequence has a further subsequence converging
locally smoothly to a solution $v$ with $0<v\le1$ and $v(0)=1$.
Proposition~\ref{prop:bounded} determines the limit uniquely.
\end{proof}

\section{Classification of critical solutions}\label{sec:neck}
\subsection{The second rescaling}
Write $U=U_{1,0}$ and set $b_*=h^{h/2}=\lim_{r\to\infty}r^h U(r)$ and
$s_*=(\gs-1)/2=(1+\rho)/h$. By Proposition~\ref{prop:bounded}, it suffices to rule out
two possibilities.

\emph{The bounded case.} If the supremum is not attained, choose $y_j$ with $u(y_j)\to\sup u$, and set
\[
 M_j=u(y_j),\qquad v_j(x)=M_j^{-1}u(y_j+M_j^{-s_*}x).
\]
By construction $v_j(0)=1$ and $\sup v_j=(\sup u)/M_j\to1$. Lemma~\ref{lem:peaks}
gives $v_j\to U$. For each fixed large $j$ there are arbitrarily distant points with
$v_j\ge1/2$, since the original maximizing sequence escapes compact sets.

\emph{The unbounded case.} Take $X_j$ with $R_j=|X_j|\to\infty$, $u(X_j)\to\infty$. We
use the exponent $s_*-1/h=\rho/h$ in the choice of center so
that the second rescaling will remain inside the region where the
first rescaling is bounded. Maximize $d(y)u(y)^{\rho/h}$ on $B_{R_j/2}(X_j)$, with $d$
the distance to its boundary. At a maximizing point $y_j$ define $M_j,v_j$ as above
and $S_j=d(y_j)M_j^{s_*}$. For $|x|<S_j$ we have
\[
 d(y_j)M_j^{\rho/h}\ge (R_j/2)u(X_j)^{\rho/h},\qquad
 \frac{R_j M_j^{1/h}}{S_j}\le\frac{2}{u(X_j)^{\rho/h}},\qquad
 v_j(x)\le(1-|x|/S_j)^{-h/\rho}.
\]
In particular, $M_j\ge u(X_j)\to\infty$ and
$R_j M_j^{1/h}=o(S_j)$, so $S_j\to\infty$. Thus $v_j\to U$ by
Lemma~\ref{lem:peaks}, with $v_j\le2^{h/\rho}$ on $B_{S_j/2}$.

For $|x|\le S_j/2$ the point $y_j+M_j^{-s_*}x$ lies in $B_{R_j/2}(X_j)$. Its distance
from the origin is between $R_j/2$ and $3R_j/2$. Applying \eqref{eq:tail} to $u$
outside a fixed ball about the origin gives $v_j(x)\ge c/(M_j R_j^h)$ there. On the
sphere of radius $C R_jM_j^{1/h}=o(S_j)$ the quantity $r^h v_j$ exceeds $2b_*$ for
sufficiently large fixed $C$.

\emph{Choice of the second radius.} In both cases let $D_j$ be the smallest positive
radius satisfying $D_j^h\max_{|x|=D_j}v_j=2b_*$. In the bounded case the points with
$v_j\ge1/2$ ensure that this value is reached. The maximum depends continuously on the
radius, and
$r^hU(r)<b_*$ for all finite $r$. Local uniform convergence gives
$D_j\to\infty$. In the unbounded case $D_j=o(S_j)$. Define
\begin{equation}\label{eq:neckscale}
 V_j(x)=D_j^h v_j(D_jx),\qquad
 F(-D^2V_j)=\delta_j V_j^{\gs},\qquad \delta_j=D_j^{-2\rho}.
\end{equation}
Here $h+2-h\gs=-2\rho$. By the choice of $D_j$, $V_j(x)\le 2b_*r^{-h}$ for $0<r=|x|\le1$.
For each fixed $L>1$, we may apply \eqref{eq:grad} on $B_{LD_j}$
to $v_j$ for all large $j$. Indeed, in the unbounded case
$4LD_j<S_j/2$ eventually. Thus
\[
 |D(V_j^{-1/h})(x)|=|D(v_j^{-1/h})(D_jx)|\le C,
 \qquad |x|\le L.
\]
On $|x|=1$ we have $V_j^{-1/h}\ge(2b_*)^{-1/h}$. The same estimate
with half this lower bound holds on $1\le |x|\le1+c_0$ for some fixed
$c_0>0$. Set $Z_j=V_j^{-1/h}$. We have $Z_j(0)=D_j^{-1}$ and
$Z_j(x)\le D_j^{-1}+C|x|$. For $0<|x|\le1$,
$Z_j(x)\ge (2b_*)^{-1/h}|x|$. Thus $Z_j$ is uniformly bounded above and away from
zero on compact subsets of $0<|x|<1+c_0$. Arzel\`a--Ascoli applied to
$Z_j$, followed by inversion, gives a subsequence of $V_j$ converging locally
uniformly to a positive locally Lipschitz function $V$. For $D_jr>K$,
\eqref{eq:tail} gives $r^h V_j(x)\ge K^h\min_{\partial B_K}v_j$.
Letting $j\to\infty$ and then $K\to\infty$, we obtain
\begin{equation}\label{eq:necklim}
 b_*r^{-h}\le V(x)\le 2b_*r^{-h},\quad 0<r\le1,
 \qquad \max_{|x|=1}V=2b_*.
\end{equation}
The limiting equation, in the viscosity sense, is
\begin{equation}\label{eq:limit}
 G(D^2V)=0,\qquad G(B)=\mathcal P_p^+(B)=\max_{\dim E=p}\tr_E B.
\end{equation}
To see this, extend $F$ by $\min_{|I|=p}s_I/p$ outside $\overline{\Pc}$ and set $F=0$ on $\partial\Pc$.
The extension is continuous, monotone in the matrix order and has the
sign of the least $p$-fold sum. Since $\delta_j V_j^{\gs}\to0$
locally uniformly away from zero, viscosity stability \cite[Section~6]{CIL}
implies that at
an upper test $\phi$ for $V$ one has $F(-D^2\phi)\le0$, or equivalently
$G(D^2\phi)\ge0$. The inequalities reverse at a lower test.
For comparison on an annulus or half-annulus in $B_L$, add
$\eps(|x|^2-L^2)$ to the subsolution. This preserves the boundary
ordering and makes the subsolution strict, since
$G(B+2\eps I_n)=G(B)+2p\eps$. If the perturbed subsolution exceeded
the supersolution somewhere, doubling the variables with penalty
$|x-y|^2/(2a)$ and applying the theorem of sums \cite[Theorem~3.2]{CIL}
would give, for small $a>0$, interior closed jets with $X\le Y$.
This is impossible since $2p\eps\le G(X)\le G(Y)\le0$.
Letting $\eps\downarrow0$ proves comparison.

We shall also use the following consequence of admissibility. On every
affine $p$-plane, $V$ is superharmonic in the part of its domain lying
in the plane. This follows by passing to the limit in the mean value
inequality for $V_j$.

\subsection{Expansion at the pole}
\begin{lemma}\label{lem:pole}
For some $b\in[b_*,2b_*]$ and $c\in\R$ one has, uniformly in direction,
\begin{equation}\label{eq:exp}
 V(x)=b r^{-h}+c+o(1),\quad r\downarrow0.
\end{equation}
If $b=b_*$ then $c>0$. Moreover, $|V(x)-V(y)|\le C|x-y|$ whenever $0<|x|=|y|$ is sufficiently small.
\end{lemma}
\begin{proof}
\emph{The leading term.}
The radial solution $r^{-h}$ of \eqref{eq:limit} is harmonic on each
punctured $p$-plane through the origin. For a general treatment of
tangents to subsolutions, see Harvey and Lawson \cite{HLT}.
Here the following argument also gives the comparison needed for the
constant term. Put
\[
 b=\liminf_{s\downarrow0}\ \min_{|x|=s}s^h V(x).
\]
By \eqref{eq:necklim}, $b_*\le b\le2b_*$. Take $s_i\downarrow0$ and
unit vectors $e_i\to e$ so that $s_i^hV(s_i e_i)\to b$. The bound on
$D(V_j^{-1/h})$ passes to a Lipschitz bound for $V^{-1/h}$, invariant
under this rescaling. Together with \eqref{eq:necklim} it gives, after
passing to a subsequence,
\[
 s_i^h V(s_i x)\longrightarrow T(x)
 \quad\text{locally uniformly in }\R^n\setminus\{0\}.
\]
By the definition of $b$, $T(x)\ge b|x|^{-h}$ and $T(e)=b$. On each
linear $p$-plane containing $e$, $T-b|x|^{-h}$ is superharmonic away
from zero. It vanishes at $e$, so the strong minimum principle gives
equality on that punctured plane. Every $x\ne0$ belongs to such a
plane. Thus $T(x)=b|x|^{-h}$.

Fix $0<R<1$. On $|x|=R$ bound $V$ from above and below by
$(b+\eps)r^{-h}+C$ and $(b-\eps)r^{-h}-C$, respectively,
with $C$ independent of $0<\eps<b/2$. These bounds hold also on
$|x|=s_i$ for large $i$, by the uniform convergence just proved on
the unit sphere. Both comparison functions solve \eqref{eq:limit}.
Letting $i\to\infty$ in the annular comparison and then
$\eps\downarrow0$ gives
\[
 |H(x)|\le C,\qquad H(x)=V(x)-b|x|^{-h},\qquad 0<|x|\le R.
\]

\emph{The spherical mean.}
Write $m(r)$ for the spherical mean of $V$. As the rotational
average of $V$, the radial function $m$ is superharmonic on every
punctured $p$-plane through zero. Consequently
$(r^{h+1}m')'\le0$ in distributions, and
$B(r)=-r^{h+1}m'(r)/h$ has a nondecreasing representative.
The function $g(t)=m(t^{-1/h})$ is concave, $g(t)=bt+O(1)$ and
$g'(t)=B(t^{-1/h})$ almost everywhere. In fact the one-sided
slopes at $t$ lie between the secant slopes on $[t,2t]$ and
$[t/2,t]$, both equal to $b+O(t^{-1})$ as $t\to\infty$. Thus $B(0+)=b$. Since $B$ is nondecreasing, $B(r)\ge b$ for $0<r<1$.
The mean $\bar H$ of $H$ satisfies
\[
 \bar H'(r)=-h r^{-h-1}(B(r)-b)\le0
 \quad\text{for almost every }r\in(0,1).
\]
It follows that $\bar H(r)\to c$ for some finite $c$. If $b=b_*$,
then $H\ge0$ on $0<r\le1$ and $\max_{\partial B_1} H=b_*$ by
\eqref{eq:necklim}. Hence $c\ge\bar H(1)>0$.

\emph{The angular oscillation.}
Let $S$ be reflection in the hyperplane $x\cdot\nu=0$, $|\nu|=1$.
In the half-annulus $s<|x|<R$, $x\cdot\nu>0$, compare
\[
 V(x)\quad\text{and}\quad (1+\eps)V(Sx)+C x\cdot\nu.
\]
Both functions solve \eqref{eq:limit}. On the flat boundary $Sx=x$ and $V>0$. On $|x|=R$,
$|V(x)-V(Sx)|\le 2L_R x\cdot\nu$, where $L_R$ is a Lipschitz constant
for $V$ on that sphere. Thus $C=2L_R$ works for every $\nu$. The same ordering holds for all small
$s$ on $|x|=s$, since $H$ is bounded and $b>0$. Apply comparison and
let $s\downarrow0$ and then $\eps\downarrow0$. Reflecting in the
opposite direction gives the reverse estimate. Taking
$\nu=(x-y)/|x-y|$ for $|x|=|y|$ and $x\ne y$, we get
$|H(x)-H(y)|\le C|x-y|$. Hence $H(x)=\bar H(r)+O(r)$, proving
\eqref{eq:exp}.
\end{proof}

\subsection{A radial derivative estimate for the rescaled solutions}\label{sec:transfer}
In their compactness argument for the Yamabe problem in dimensions
$n\le24$, Khuri, Marques and Schoen \cite[proof of Lemma~8.2]{KMS}
rescale at the second critical radius of a weighted spherical mean.
The resulting harmonic profile $a r^{2-n}+a$, $a>0$, contradicts
their local Pohozaev sign restriction \cite[Theorem~7.1]{KMS}.
For \eqref{eq:main}, the maximum condition on $\partial B_1$ in
\eqref{eq:necklim} gives $c>0$ through the spherical mean when $b=b_*$. To use this
sign in the comparison of gradient quotients we need a derivative estimate for $V_j$
on fixed spheres.

Put $\Phi=b r^{-h}$, $H_j=V_j-\Phi$. In the expansion of $|DV_j|^2$ the term linear in
$DH_j$ is $-2hb r^{-h-1}\partial_r H_j$. Thus a lower bound for $r\partial_r H_j$
gives the required upper bound on this term. Lemma~\ref{lem:rough} controls the
quadratic term, and Lemma~\ref{lem:radialtransfer} supplies the one-sided bound by
differentiating the equation for $V_j$ before taking the limit.

\begin{lemma}\label{lem:rough}
There exist $C>0$ and $\omega_R\downarrow0$ as $R\downarrow0$
such that for all sufficiently small $R$, all $0<\tau<R$ and all
$j\ge j_0(\tau,R)$,
\begin{equation}\label{eq:rough}
 |H_j-c|\le\omega_R,\qquad r^{h+2}|DH_j|^2\le C\omega_R,
 \quad \tau\le r\le R.
\end{equation}
\end{lemma}
\begin{proof}
Set $\omega_R=R+2\sup_{0<|x|\le2R}|V(x)-\Phi(x)-c|$.
By \eqref{eq:exp} and local uniform convergence, $\omega_R\to0$ and
$|H_j-c|\le\omega_R$ on $\tau/2\le|x|\le2R$ for large $j$. At a point $x$ with $\tau\le r=|x|\le R$ let
$s=\sqrt{\omega_R}\,r^{(h+2)/2}$ and subtract from $V_j$ the affine function $L_x$ tangent to
$\Phi+c$ at $x$. On $B_s(x)$ Taylor's theorem gives $|V_j-L_x|\le C\omega_R$, since
$s/r\le1/2$ for small $R$ and
$s^2\sup_{B_s(x)}|D^2\Phi|\le Cs^2r^{-h-2}=C\omega_R$. Rescale space by $s$ and height by $\omega_R$. More
precisely, the function
$w(y)=(L_x(x+sy)-V_j(x+sy))/\omega_R$ satisfies
\[
 F(D^2w(y))=r^{h+2}\delta_j V_j(x+sy)^{\gs},\qquad |w|\le C\quad\text{in } B_1.
\]
Here $D_y^2w=-(s^2/\omega_R)D^2V_j$ and $s^2/\omega_R=r^{h+2}$.
Denote the right-hand side by $f_{j,x}$. By \eqref{eq:grad} applied to $v_j$ and \eqref{eq:neckscale},
$|DV_j(x)|=D_j^{h+1}|Dv_j(D_jx)|\le C V_j(x)^{1+1/h}$.
Thus $|V_j|+|DV_j|\le C_{\tau,R}$ on the enlarged annulus.
Hence $\|f_{j,x}\|_{C^1(B_1)}\le C_{\tau,R}\delta_j$ uniformly in $x$.
For $j\ge j_0(\tau,R)$ the product equation
$\mathcal M_p[w]=(pf_{j,x})^N$ has right-hand side of Lipschitz norm
at most one. The gradient estimate in Section~\ref{sec:est} gives
\[
 \frac{s}{\omega_R}|DH_j(x)|=|D_yw(0)|\le C,\qquad
 r^{h+2}|DH_j(x)|^2\le C^2\omega_R,
\]
where $C$ is independent of both radii.
\end{proof}

\begin{lemma}\label{lem:radialtransfer}
If $c>0$, then
\begin{equation}\label{eq:return}
 \liminf_{r\downarrow0}\ \liminf_{j\to\infty}
       \min_{|x|=r} r\,\partial_r H_j(x)\ \ge0.
\end{equation}
\end{lemma}
\begin{proof}
\emph{Step 1. Two properties of the linearized operator.}
Let $a=DF(-D^2V_j)$, $T=\tr a\ge1$, $\LL=a^{ij}\partial_{ij}$, and $f_j=\delta_j
V_j^{\gs}$. First, $\LL(r^{-h})\le0$ since $-D^2(r^{-h})\in\overline{\Pc}$ and the
differential of a concave homogeneous $F$ is nonnegative on this closed cone. In
particular $\LL H_j\ge-f_j$.

Second, if $\lambda_i<0$ is an eigenvalue of $-D^2V_j$, then $a_i\ge c_1T$ for
$c_1=c_1(n,p)>0$. Indeed, for each $p$-set omitting $i$ choose an index with positive
eigenvalue (the subset sum is positive), and replace that index by $i$. The sum
decreases and remains positive, so its reciprocal increases. Each resulting set has at
most $n-p$ preimages, since a preimage is determined by the removed index outside that
set. Thus $\sum_{I\not\ni i}s_I^{-1}\le(n-p)\sum_{I\ni i}s_I^{-1}$. By
\eqref{eq:weights}, $a_i/T\ge c_1=1/[p(n-p+1)]$.

Put $K=hV_j+x\cdot DV_j=hH_j+x\cdot DH_j$. Differentiating the equation gives
\begin{equation}\label{eq:K}
 \LL K=\delta_j V_j^{\gs-1}\{(h\gs-h-2)V_j-\gs K\}.
\end{equation}
In fact $\LL V_j=-f_j$, $\LL(\partial_k V_j)=-\partial_k f_j$ and
\[
 \LL(x\cdot DV_j)=-2f_j-x\cdot Df_j
 =-2f_j-\gs\delta_j V_j^{\gs-1}(K-hV_j).
\]
On a fixed annulus
$V_j$ and $DV_j$ are bounded, so $|\LL K|+f_j\le C_{\tau,R}\delta_j$.

\emph{Step 2. An interior minimum on a fixed annulus.}
If \eqref{eq:return} fails, there exist $\zeta>0$ and $r_i\downarrow0$
such that, for each $i$,
\[
 \min_{|x|=r_i}r_i\,\partial_rH_j(x)<-\zeta
 \quad\text{for infinitely many }j.
\]
Write $\Psi(t)=ht-t^2$. Choose $0<R<1$ so small that for every fixed $0<\tau<R$,
\eqref{eq:rough} gives
\[
 H_j>c/2,\qquad |\Psi(H_j)-\Psi(c)|<\zeta/12,
 \quad \tau\le r\le R,\ j\ge j_0(\tau,R).
\]
We also require $C\omega_R\le\zeta/12$ in the projection estimate below, where $C$
depends only on $n,p,b,c$ and the constant in \eqref{eq:rough}.

On $\partial B_R$, choose $B>0$ so that $B>|r\partial_rH_j|+\zeta+1$ for all large $j$, using \eqref{eq:rough}. Choose $0<\eta<1$ with $B\eta<\min\{h(h+1)b/2,c_1\zeta^2/16\}$. Consider
\begin{equation}\label{eq:pen}
 J_j=K-H_j^2+\sigma r^{-h}+B(r/R)^\eta
 =\Psi(H_j)+r(H_j)_r+\sigma r^{-h}+B(r/R)^\eta
\end{equation}
on an annulus $\tau\le r\le R$, with the inner radius to be chosen below. Choose one
of the radii $r_i<R$ from the contradiction sequence with $B(r_i/R)^\eta<\zeta/12$,
then $\sigma>0$ so small that $\sigma r_i^{-h}<\zeta/12$. Finally choose a fixed
$\tau<r_i$ so small that $\sigma\tau^{-h}$ dominates the bound
$C\sqrt{\omega_R}\tau^{-h/2}+\zeta+1$ for $|r\partial_rH_j|+\zeta+1$ on the inner
sphere.
For infinitely many large $j$ a point on $|x|=r_i$ satisfies
$J_j<\Psi(c)-3\zeta/4$, whereas on both boundary spheres
$J_j>\Psi(c)$. At an interior minimum, nonnegativity of the two
penalties therefore gives $r\partial_rH_j<-\zeta/3$. Thus $R,B,\eta,r_i,\sigma,\tau$
are fixed, in this order, before we let
$j\to\infty$ along the selected subsequence. In particular the
inner boundary choice is possible because
$\tau^{h}(\sqrt{\omega_R}\tau^{-h/2}+\zeta+1)\to0$ for fixed $R$.

\emph{Step 3. The estimate in the positive eigenspace.}
At the minimum, set $e=x/r$. Differentiating \eqref{eq:pen} with
$K=hH_j+x\cdot DH_j$ and using $DJ_j=0$ gives
\[
 rD^2H_j\,e=(2H_j-h-1)DH_j+
 \{h\sigma r^{-h-1}-B\eta(r/R)^\eta/r\}e.
\]
Adding $D^2\Phi\,e=h(h+1)b r^{-h-2}e$ after division by $r$ gives
\begin{align*}
 D^2V_j\,e &= t e+(2H_j-h-1)DH_j/r,\\
 t&=h((h+1)b+\sigma)r^{-h-2}-B\eta(r/R)^\eta/r^2
       \ \ge c_2r^{-h-2}.
\end{align*}
The last bound follows from $r^h(r/R)^\eta\le1$ and
$B\eta<h(h+1)b/2$, with $c_2=h(h+1)b/2$. Let $\Pi_-$ and $\Pi_+$ project onto the nonpositive and positive
eigenspaces of $D^2V_j$, respectively. Since $tI_n-D^2V_j\ge tI_n$ on the range of
$\Pi_-$,
projection of the preceding identity gives $|\Pi_-e|\le C r^{h+1}|DH_j|$. Consequently
\[
 |\Pi_+DH_j|\ge |e\cdot DH_j|-|\Pi_-e||DH_j|
 \ge (\zeta/3-C\omega_R)/r\ge \zeta/(4r)
\]
by \eqref{eq:rough} and the choice of $R$. The constant in $C\omega_R$ depends only on
the fixed bound on $|H_j|$ and on $n,p,b$. The range of $\Pi_+$ is precisely the negative spectral subspace
of $-D^2V_j$. Since $a$ is diagonal in the same basis, Step~1 gives $a(DH_j,DH_j)\ge c_1T\zeta^2/(16r^2)$.

At the same minimum, $\LL(-H_j^2)\le2H_j f_j-2a(DH_j,DH_j)$, since $H_j>0$. Also
$\LL(\sigma r^{-h})\le0$ and $\LL(B(r/R)^\eta)\le B\eta T/r^2$ by the radial Hessian
formula. Combining these inequalities and \eqref{eq:K} gives, with $o_j(1)$ bounded by
$C_{\tau,R}\delta_j$ since $T\ge1$,
\[
 0\le\LL J_j/T\le o_j(1)+(B\eta-c_1\zeta^2/8)/r^2.
\]
The coefficient of $r^{-2}$ is at most $-c_1\zeta^2/16$ by our choice of $\eta$.
Sending $j\to\infty$ with $\tau,R$ fixed gives the contradiction. This proves
\eqref{eq:return}.
\end{proof}

\Needspace{6\baselineskip}
\subsection{Comparison of the gradient quotient on a fixed sphere}
\begin{proof}[Proof of Theorem~\ref{thm:main}\,\textup{(ii)}]
For each fixed small $r$, Lemma~\ref{lem:localmax} gives
\[
 \max_{|x|=r}P[v_j](D_jx)\ge P[v_j](0)\ge v_j(0)=1.
\]
For a positive function
$w$ set $Q[w]=|Dw|^2/w^{2+2/h}$ and write $Q_j=Q[V_j]$. The two rescalings give
\begin{equation}\label{eq:transferexact}
 Q_j(x)=Q[v_j](D_jx)=M_j^{-\alpha}Q[u](y_j+M_j^{-s_*}D_jx).
\end{equation}
Indeed, in \eqref{eq:transferexact} the factor in the second rescaling is
$D_j^{2h+2-h(2+2/h)}=1$, and the first rescaling gives $M_j^{2/h-2s_*}=M_j^{-\alpha}$.
Thus the sphere $|x|=r$ corresponds to $\partial B_{M_j^{-s_*}D_jr}(y_j)$ for the
original solution. Since $v_j(D_jx)=D_j^{-h}V_j(x)\to0$ uniformly on each fixed
sphere, \eqref{eq:W} gives
\begin{equation}\label{eq:lowerQ}
 \liminf_{j\to\infty}\max_{|x|=r} Q_j(x)\ge h.
\end{equation}
Indeed, at a boundary point maximizing $P[v_j]$ the quotient is
$hP^\alpha(1-(v_j/P)^\beta)\ge h(1-v_j^\beta)$ for all large $j$.

If $b>b_*$, \eqref{eq:rough} gives $r^{h+1}|DH_j|\le C\sqrt{\omega_R}\,r^{h/2}$ on each fixed sphere
for all large $j$. Together with $V_j=br^{-h}+O(1)$ this yields
$\lim_{r\downarrow0}\limsup_j\max_{|x|=r}Q_j=h^2b^{-2/h}<h$, contrary to
\eqref{eq:lowerQ}. If $b=b_*$, Lemma~\ref{lem:pole} gives $c>0$. The exact identity is
\[
 \frac{Q_j}{h^2b^{-2/h}}=
 \left(1-\frac{2r^{h+1}}{hb}(H_j)_r+
 \frac{r^{2h+2}}{h^2b^2}|DH_j|^2\right)
 \left(1+\frac{r^hH_j}{b}\right)^{-2-2/h}.
\]
For small $R$ the absolute value of $r^hH_j/b$ is at most $1/2$ on
the fixed annulus for large $j$. Taylor expansion gives
\begin{align*}
 \frac{Q_j}{h^2b^{-2/h}}
  &=1-\frac{2r^h}{hb}\{r(H_j)_r+(h+1)H_j\}+E_j,\\
 |E_j|&\le C\bigl(\omega_R r^h+r^{2h}+\sqrt{\omega_R}\,r^{3h/2}\bigr)
 \qquad(\tau\le r\le R).
\end{align*}
For each fixed $0<\tau<R$ these estimates hold for all sufficiently large $j$. The
quadratic gradient term is bounded by $C r^{2h+2}|DH_j|^2\le C\omega_R r^h$. The
product of the two linear corrections gives the last error term.

Both $r\partial_r H_j$ and $H_j$ enter the linear correction with negative
coefficients. We may therefore use their respective minima on each fixed
sphere to bound $Q_j$ from above, even if the minima occur at different
points. First let
$j\to\infty$ for each fixed $r>0$, taking $\tau=r/2$. Then let $r\downarrow0$ and
finally $R\downarrow0$. By \eqref{eq:return} and \eqref{eq:exp},
\[
 \limsup_{r\downarrow0}\limsup_{j\to\infty}
 \max_{|x|=r}\frac{Q_j/(h^2b^{-2/h})-1}{r^h}
 \le -\frac{2(h+1)c}{hb}<0.
\]
Since $h^2b_*^{-2/h}=h$, there are $a>0$ and $r_0>0$ such that, for each fixed
$0<r<r_0$, $\limsup_j\max_{|x|=r}Q_j\le h(1-ar^h)$. Fix $r\in(0,r_0)$. For all
sufficiently large $j$ the upper estimate gives $\max_{|x|=r}Q_j\le h(1-ar^h/2)$,
while \eqref{eq:lowerQ} gives $\max_{|x|=r}Q_j\ge h(1-ar^h/4)$. The two estimates are
incompatible. It follows that $u$ attains its finite supremum.
Proposition~\ref{prop:bounded} now gives \eqref{eq:bubble}.
\end{proof}

\section*{Acknowledgements}
This work was supported by the Natural Science Foundation of Heilongjiang
Province (Grant No.~PL2025A006) and Program for Young Talents of Basic
Research in University of Heilongjiang Province (Grant No.~YQJH2025116).
AI tools assisted with mathematical exploration and manuscript preparation.
All AI assisted content was carefully revised by the authors. The authors
take responsibility for the content of the manuscript, including all
mathematical statements and proofs.


\end{document}